\documentclass[a4paper]{amsart}
\usepackage{amssymb}
\usepackage{hyperref}
\hypersetup{
  hidelinks,
}
\newtheorem{thm}{Theorem}[section]
\newtheorem{lem}[thm]{Lemma}
\newtheorem{prop}[thm]{Proposition}
\newtheorem{cor}[thm]{Corollary}
\theoremstyle{definition}

\newtheorem{remark}[thm]{Remark}
\numberwithin{equation}{section}

\newcommand{\C}{\mathbb{C}}
\newcommand{\R}{\mathbb{R}}
\newcommand{\Z}{\mathbb{Z}}
\newcommand{\Q}{\mathbb{Q}}
\newcommand{\Coeff}{\mathbb{K}}
\newcommand{\Fl}{\mathcal{F}\ell}
\newcommand{\Gr}{\mathrm{Gr}}
\newcommand{\aff}{\mathrm{aff}}
\newcommand{\Sat}{\mathrm{Sat}}
\newcommand{\functorZ}{\mathbf{Z}}

\DeclareMathOperator{\supp}{supp}
\DeclareMathOperator{\Hom}{Hom}
\DeclareMathOperator{\Perv}{Perv}
\DeclareMathOperator{\Rep}{Rep}
\DeclareMathOperator{\Stab}{Stab}
\DeclareMathOperator{\wt}{wt}

\title{Stability of affine $p$-Kazhdan-Lusztig polynomials}
\author{Noriyuki Abe}
\address{Graduate School of Mathematical Sciences, the University of Tokyo, 3-8-1 Komaba, Meguro-ku, Tokyo 153-8914, Japan.}
\email{abenori@ms.u-tokyo.ac.jp}
\begin{document}
\begin{abstract}
We prove that affine $p$-Kazhdan-Lusztig polynomials have a stability property: for sufficiently anti-dominant translations, they depend only on the translation modulo a power of $p$.
\end{abstract}

\maketitle

\section{Introduction}
One of the important problems in representation theory is to find a formula for the irreducible characters.
The famous Kazhdan-Lusztig conjecture~\cite{MR560412} (proved by Beilinson-Bernstein~\cite{MR610137} and Brylinski-Kashiwara~\cite{MR632980}) gives a formula for the characters of  irreducible highest weight modules over complex reductive Lie algebras in terms of Kazhdan-Lusztig polynomials.
Since then, Kazhdan-Lusztig polynomials have turned out to describe irreducible characters in various representation-theoretic settings.

Lusztig~\cite{MR604598} conjectured that the characters of irreducible algebraic representations of reductive groups over a field of characteristic $p > 0$ are described by affine Kazhdan-Lusztig polynomials.
In connection with this, Jantzen~\cite{MR486093} found a stability property of the multiplicities of irreducible representations in standard modules of reductive groups over a field of characteristic $p > 0$.
Therefore, we can expect that the affine Kazhdan-Lusztig polynomials also have a stability property.
Lusztig~\cite{MR591724} proved this stability property.

However, Williamson~\cite{MR3671935} found a counterexample to Lusztig's conjecture.
Instead, Riche-Williamson~\cite{MR3805034} conjectured that $p$-Kazhdan-Lusztig polynomials describe the characters of indecomposable tilting modules.
As a consequence of this conjecture, if $p\ge 2h - 2$, where $h$ is the Coxeter number, then irreducible characters are described by $p$-Kazhdan-Lusztig polynomials (cf.\ \cite{MR3868004,MR4275245}).
We note that this conjecture was proved by Achar-Makisumi-Riche-Williamson~\cite{MR3868004} and Riche-Williamson~\cite{MR4517647}.

In this paper, we consider the stability property of $p$-Kazhdan-Lusztig polynomials.
As one can see from an example in type $A_{1}^{(1)}$ (cf.\ Appendix~\ref{appendix:examples in type A_1^1}), $p$-Kazhdan-Lusztig polynomials do not have the same stability property as the affine Kazhdan-Lusztig polynomials.
On the other hand, when $p \ge 2h - 2$, using Donkin's tensor product formula, one can prove that, after translation by sufficiently dominant elements, the value at $1$ of an anti-spherical $p$-Kazhdan-Lusztig polynomial depends only on the translation modulo $p^{r}$ for some $r$.
Combining this with the formula by Riche-Williamson~\cite[Theorem~1.4]{MR4275245}, one can show that spherical $p$-Kazhdan-Lusztig polynomials also have a similar stability property.
The aim of this paper is to prove that this stability property holds on the level of polynomials.

We now state our main theorem.
Let $(X,\Phi,X^{\vee},\Phi^{\vee})$ be a root datum, $W$ the finite Weyl group, and $\widetilde{W} = W\ltimes X^{\vee}$ the extended affine Weyl group.
Fix a positive root system $\Phi^{+}\subset \Phi$ and let $\ell$ be the length function on $\widetilde{W}$.
For $\lambda\in X^{\vee}$, let $t(\lambda)\in \widetilde{W}$ be the corresponding element.
We say that a statement holds for sufficiently anti-dominant $\lambda$ if there exists $N > 0$ such that it holds for any $\lambda\in X^{\vee}$ satisfying $\langle\alpha,\lambda\rangle < -N$ for all $\alpha\in\Phi^{+}$.
Let $x,y\in \widetilde{W}$.
It is known that if $\lambda$ is sufficiently anti-dominant, then $\ell(t(\lambda)y) - \ell(t(\lambda)x)$ does not depend on $\lambda$ (cf.\ Lemma~\ref{lem:generic Bruhat order} (1)).
Take $r\in \Z_{>0}$ such that $2p^{r} > \ell(t(\lambda)y) - \ell(t(\lambda)x)$ for sufficiently anti-dominant $\lambda$.
Let ${}^{p}h_{x,y}$ be the $p$-Kazhdan-Lusztig polynomial.
Then the main theorem is the following.
\begin{thm}\label{thm:main theorem}
Let $x,y\in \widetilde{W}$.
If $\lambda,\mu$ are sufficiently anti-dominant and $\lambda - \mu \in p^{r}X^{\vee}$, then ${}^{p}h_{t(\lambda)x,t(\lambda)y} = {}^{p}h_{t(\mu)x,t(\mu)y}$.
\end{thm}

\begin{remark}
If $\lambda$ is sufficiently anti-dominant, then $t(\lambda)x$ is maximal in $Wt(\lambda)x$.
Hence, ${}^{p}h_{t(\lambda)x,t(\lambda)y}$ is equal to a spherical $p$-Kazhdan-Lusztig polynomial.
Therefore, the theorem is equivalent to the stability property of spherical $p$-Kazhdan-Lusztig polynomials.
\end{remark}

In contrast to the usual Kazhdan-Lusztig polynomials (the case of characteristic $0$), $p$-Kazhdan-Lusztig polynomials can be defined only via categorification.
In the proof, we realize $p$-Kazhdan-Lusztig polynomials as the dimensions of the stalks of parity sheaves.
We compare the two polynomials using convolution with a central sheaf.

Assume that $\mu - \lambda$ is anti-dominant. (We can reduce to this case.)
Let $\Fl$ be the affine flag variety, $I$ the corresponding Iwahori subgroup, $V$ the irreducible representation of the dual group $G^{\vee}$ with lowest weight $(\mu - \lambda)/p^{r}$ and $V^{[r]}$ its $r$-th Frobenius twist.
Consider the central sheaf $\mathcal{Z}$ corresponding to $V^{[r]}$ and also the functor $\mathcal{F}\mapsto \mathcal{F}\star \mathcal{Z}$ on the category of constructible complexes on $\Fl$ which are smooth on each $I$-orbit, where $\star$ is the convolution product.
As proved in \cite{AcharRiche-CentralSheaves}, $\mathcal{Z}$ has a filtration whose graded pieces are Wakimoto sheaves.
Therefore, each object $\mathcal{F}\star \mathcal{Z}$ also has a filtration.
The filtration on $\mathcal{Z}$ is parameterized by the weights of $V^{[r]}$.
The differences between the lowest weight of $V^{[r]}$ and the other weights are divisible by $p^{r}$.
Therefore, in some sense, we can ignore the graded pieces coming from the other weights when calculating the stalk at $t(\mu)x$.
Focusing on the lowest weight, one can show that the two polynomials coincide.

\subsection*{Use of AI}
The initial proof of the main theorem was generated by ChatGPT 5.6-Sol.
The author streamlined and simplified the argument and wrote all the proofs in this paper.
Claude and ChatGPT were used to check the manuscript for errors.
The author takes full responsibility for the content of this paper.

\subsection*{Acknowledgements}
The author thanks Ivan Losev for raising the question answered in this paper.
The author is supported by JSPS KAKENHI Grant Number 23H01065.

\section{Proof}
\subsection{Notation}
Throughout this paper, we use the following notation.
Let $\Coeff$ be a field of characteristic $p > 0$.
Let $(X,\Phi,X^{\vee},\Phi^{\vee})$ be a root datum, $G$ a connected reductive group over $\C$ with the root datum $(X,\Phi,X^{\vee},\Phi^{\vee})$, and $T$ a maximal torus of $G$.
Fix a positive root system $\Phi^{+}\subset \Phi$ and let $B\subset G$ be the corresponding Borel subgroup containing $T$.
Set $\Phi^{-} = -\Phi^{+}$.
Let $W$ be the finite Weyl group of $G$ and $\widetilde{W} = W\ltimes X^{\vee}$ the extended affine Weyl group of $G$.
For $\lambda\in X^{\vee}$, the element $\lambda\in X^{\vee}\subset \widetilde{W}$ is denoted by $t(\lambda)$.
We consider the fundamental alcove $\{v\in X^{\vee}\otimes_{\Z}\R\mid 0 < \langle \alpha,v\rangle < 1\ (\alpha\in \Phi^{+})\}$ and let $S_{\aff}\subset W_{\aff}$ be the set of reflections corresponding to the walls of this alcove.
The group $W_{\aff}$ generated by $S_{\aff}$ is equal to $W\ltimes \Z\Phi^{\vee}$ and $(W_{\aff},S_{\aff})$ is a Coxeter system.
The length function $\ell\colon W_{\aff}\to \Z_{\ge 0}$ is calculated as
\begin{equation}\label{eq:length formula}
\ell(t(\lambda)w) = \sum_{\alpha\in\Phi^{+},\ w^{-1}(\alpha)\in\Phi^{+}}\lvert \langle \alpha,\lambda\rangle\rvert + \sum_{\alpha\in\Phi^{+},\ w^{-1}(\alpha)\in\Phi^{-}}\lvert \langle \alpha,\lambda\rangle - 1\rvert,
\end{equation}
cf.\ \cite[(2.4.1)]{MR1976581}.
This gives the extension of the length function to $\widetilde{W}$ by the same formula.
Since $(W_{\aff},S_{\aff})$ is a Coxeter system, it has the Bruhat order denoted by $\ge$.
The Bruhat order is extended to $\widetilde{W}$ by $x_{1}\omega_{1}\ge x_{2}\omega_{2}$ if and only if $x_{1}\ge x_{2}$ and $\omega_{1} = \omega_{2}$ where $x_{1},x_{2}\in W_{\aff}$ and $\ell(\omega_{1}) = \ell(\omega_{2}) = 0$.

The set of affine roots $\Phi_{\aff}$ is defined as $\Phi_{\aff} = \Phi\times\Z$ and the set of positive affine roots is $\Phi_{\aff}^{+} = (\Phi^{+}\times\Z_{\ge 0})\sqcup (\Phi^{-}\times\Z_{>0})$.
We put $\Phi^{-}_{\aff} = -\Phi^{+}_{\aff}$.
We have an action of $\widetilde{W}$ on $\Phi_{\aff}$ defined by $x(\alpha,n) = (w(\alpha),n - \langle \alpha,\lambda\rangle)$ for $x = wt(\lambda)\in \widetilde{W}$.
For $(\alpha,k)\in \Phi_{\aff}$, the reflection $s_{(\alpha,k)}$ corresponding to $(\alpha,k)$ is $s_{\alpha}t(k\alpha^{\vee})$.

We consider the loop group $LG = G((t))$, $L^{+}G = G[[t]]$, the Iwahori subgroup $I\subset L^{+}G$ which is the inverse image of the Borel subgroup opposite to $B$ under $L^{+}G\to G$, and the affine flag variety $\Fl = LG/I$.
We have $N_{LG}(LT)/L^{+}T\simeq \widetilde{W}$, where $t(\lambda)$ corresponds to the class of $\lambda(t)\in LT$, and this gives the bijection between $\widetilde{W}$ and the set of $I$-orbits in $\Fl$.
We write $\Fl_{w}$ for the $I$-orbit corresponding to $w\in \widetilde{W}$.
We have $w_{1}\le w_{2}$ if and only if $\overline{\Fl_{w_{1}}}\subset \overline{\Fl_{w_{2}}}$.

For an $I$-stable locally closed subset $X\subset \Fl$, let $D^{b}_{(I)}(X)$ be the bounded derived category of constructible $\Coeff$-complexes on $X$ which are smooth on each $I$-orbit.
For $w\in \widetilde{W}$ such that $\Fl_{w}\subset X$, let $j^{X}_{w}\colon \Fl_{w}\hookrightarrow X$ be the inclusion.
We denote by $\Delta^{X}(w) = j^{X}_{w!}\Coeff_{\Fl_{w}}[\ell(w)]$ and $\nabla^{X}(w) = j^{X}_{w*}\Coeff_{\Fl_{w}}[\ell(w)]$ the standard and costandard objects on $X$ where $\Coeff_{\Fl_{w}}$ is the constant sheaf on $\Fl_{w}$.
Let $\mathcal{E}^{X}(w)\in D^{b}_{(I)}(X)$ be the indecomposable parity sheaf on $X$ supported on $\overline{\Fl_{w}}\cap X$ extending $\Coeff_{\Fl_{w}}[\ell(w)]$ if it exists.
It is known that $\mathcal{E}^{\Fl}(w)$ exists~\cite[Theorem~4.6]{MR3230821} and $\mathcal{E}^{X}(w) = \mathcal{E}^{\Fl}(w)|_{X}$ if $X\cap \overline{\Fl_{w}}$ is open in $\overline{\Fl_{w}}$~\cite[Proposition~2.11]{MR3230821}.
Then the $p$-Kazhdan-Lusztig polynomial ${}^{p}h_{x,w}(v)\in \Z[v,v^{-1}]$ (where $v$ is an indeterminate) is defined by
\[
{}^{p}h_{x,w}(v) = \sum_{k\in \Z}\dim H^{k}(\mathcal{E}^{\Fl}(w))_{x}v^{-k-\ell(x)}.
\]
Note that, since $\mathcal{E}^{\Fl}(w)|_{\Fl_{x}}$ is smooth and $\Fl_{x}$ is an affine space, we have
\begin{align*}
\dim H^{k}(\mathcal{E}^{\Fl}(w))_{x} & = \dim \Hom_{D^{b}_{(I)}(\Fl_{x})}(H^{k}(\mathcal{E}^{\Fl}(w))|_{\Fl_{x}},\Coeff_{\Fl_{x}})\\
& = \dim \Hom_{D^{b}_{(I)}(\Fl_{x})}(\mathcal{E}^{\Fl}(w)|_{\Fl_{x}},\Coeff_{\Fl_{x}}[-k])\\
& = \dim \Hom_{D^{b}_{(I)}(\Fl)}(\mathcal{E}^{\Fl}(w),\nabla^{\Fl}(x)[-\ell(x)-k]).
\end{align*}

\subsection{Comparison}
The following proposition is the starting point of our proof.
\begin{prop}\label{prop:starting proposition}
Let $X_{1}, X_{2}$ be closed $I$-stable subsets of $\Fl$ and $U_{1}\subset X_{1},\  U_{2}\subset X_{2}$ open $I$-stable subsets.
Take $A_{i}\subset \widetilde{W}$ such that $U_{i} = \bigsqcup_{w\in A_{i}}\Fl_{w}$.
Let $\Xi\colon A_{1}\to A_{2}$ be a map and $\mathbf{F}\colon D^{b}_{(I)}(X_{1})\to D^{b}_{(I)}(X_{2})$ a $\Coeff$-linear triangulated functor with the following properties:
\begin{enumerate}
\item If $\mathcal{F}\in D^{b}_{(I)}(X_{1})$ and $A'\subset A_{1}$ satisfies $\supp \mathcal{F}\subset (X_{1}\setminus U_{1})\cup \bigcup_{w\in A'}\Fl_{w}$, then $\supp \mathbf{F}(\mathcal{F})\subset (X_{2}\setminus U_{2})\cup \bigcup_{w\in \Xi(A')}\Fl_{w}$.\label{enum:starting prop, support}
\item For each $w\in A_{1}$, $\mathbf{F}(\Delta^{X_{1}}(w))$ (resp.\ $\mathbf{F}(\nabla^{X_{1}}(w))$) has a finite filtration.
The standard object $\Delta^{X_{2}}(\Xi(w))$ (resp.\ the costandard object $\nabla^{X_{2}}(\Xi(w))$) appears once in the graded pieces and the other graded pieces are supported on $X_{2}\setminus U_{2}$.\label{enum:starting prop, standard objects}
\item The map $\Xi$ is an isomorphism of ordered sets.\label{enum:starting prop, ordered sets}
\item There exists $d\in\Z$ such that $\ell(\Xi(x))  - \ell(x) = d$ for each $x\in A_{1}$.\label{enum:starting prop, length}
\end{enumerate}
Then $\mathbf{F}$ induces an equivalence of categories $\mathbf{F}'\colon D^{b}_{(I)}(U_{1})\simeq D^{b}_{(I)}(U_{2})$.
Moreover, $\mathbf{F}'(\Delta^{U_{1}}(w))\simeq \Delta^{U_{2}}(\Xi(w))$, $\mathbf{F}'(\nabla^{U_{1}}(w))\simeq \nabla^{U_{2}}(\Xi(w))$ and $\mathbf{F}'(\mathcal{E}^{\Fl}(w)|_{U_{1}})\simeq \mathcal{E}^{\Fl}(\Xi(w))|_{U_{2}}$ for each $w\in A_{1}$.
\end{prop}

\begin{proof}
Let $j_{i}\colon U_{i}\hookrightarrow X_{i}$ be the inclusion.
By condition (\ref{enum:starting prop, support}), the functor $j_{2}^{*}\circ\mathbf{F}$ kills all objects supported on $X_{1}\setminus U_{1}$.
Hence, there exists a triangulated functor $\mathbf{F}'\colon D^{b}_{(I)}(U_{1})\to D^{b}_{(I)}(U_{2})$ such that $j_{2}^{*}\circ \mathbf{F}\simeq \mathbf{F}'\circ j_{1}^{*}$.
We prove that $\mathbf{F}'$ is an equivalence of categories.

The facts $\mathbf{F}'(\Delta^{U_{1}}(w))\simeq \Delta^{U_{2}}(\Xi(w))$ and $\mathbf{F}'(\nabla^{U_{1}}(w))\simeq \nabla^{U_{2}}(\Xi(w))$ follow from condition (\ref{enum:starting prop, standard objects}).
We prove that $\mathbf{F}'$ is fully faithful.
Since $D^{b}_{(I)}(U_{1})$ is generated by $\{\Delta^{U_{1}}(w)\mid w\in A_{1}\}$ or $\{\nabla^{U_{1}}(w)\mid w\in A_{1}\}$ as a triangulated category, it is sufficient to prove that $\mathbf{F}'$ induces an isomorphism $\Hom_{D^{b}_{(I)}(U_{1})}(\Delta^{U_{1}}(x),\nabla^{U_{1}}(y)[n])\simeq \Hom_{D^{b}_{(I)}(U_{2})}(\Delta^{U_{2}}(\Xi(x)),\nabla^{U_{2}}(\Xi(y))[n])$ for $x,y\in A_{1}$ and $n\in \Z$.
Let $f_{w}\colon \Delta^{U_{1}}(w)\to \nabla^{U_{1}}(w)$ be the canonical morphism.
Then we have
\[
\Hom_{D^{b}_{(I)}(U_{1})}(\Delta^{U_{1}}(x),\nabla^{U_{1}}(y)[n])
=
\begin{cases}
\Coeff f_{x} & (x=y,n=0),\\
0 & (\text{otherwise}).
\end{cases}
\]
Since we also have a similar formula for $\Hom_{D^{b}_{(I)}(U_{2})}(\Delta^{U_{2}}(\Xi(x)),\nabla^{U_{2}}(\Xi(y))[n])$, it is sufficient to prove that $\mathbf{F}'(f_{w})\ne 0$ for each $w\in A_{1}$.

Take $\mathcal{G}\in D^{b}_{(I)}(U_{1})$ with the distinguished triangle $\Delta^{U_{1}}(w)\xrightarrow{f_{w}}\nabla^{U_{1}}(w)\to \mathcal{G}\xrightarrow{+1}$.
Then we have a distinguished triangle $\Delta^{U_{2}}(\Xi(w))\xrightarrow{\mathbf{F}'(f_{w})}\nabla^{U_{2}}(\Xi(w))\to \mathbf{F}'(\mathcal{G})\xrightarrow{+1}$.
Since $\supp \mathcal{G}\subset \bigcup_{x\in A_{1},x<w}\Fl_{x}$, we have $\supp \mathbf{F}'(\mathcal{G})\subset \bigcup_{x\in A_{1},x<w}\Fl_{\Xi(x)}$ by condition (\ref{enum:starting prop, support}).
In particular, $\mathbf{F}'(\mathcal{G})|_{\Fl_{\Xi(w)}} = 0$ and hence $\mathbf{F}'(f_{w})$ is an isomorphism on $\Fl_{\Xi(w)}$.
Therefore, $\mathbf{F}'(f_{w})\ne 0$.

Since $D^{b}_{(I)}(U_{2})$ is generated by $\{\Delta^{U_{2}}(w)\mid w\in A_{2}\}$ as a triangulated category, $\mathbf{F}'(\Delta^{U_{1}}(w))\simeq \Delta^{U_{2}}(\Xi(w))$ and the full faithfulness of $\mathbf{F}'$ imply that $\mathbf{F}'$ is essentially surjective.

Finally, we prove $\mathbf{F}'(\mathcal{E}^{U_{1}}(w))\simeq \mathcal{E}^{U_{2}}(\Xi(w))$.
Since $\mathbf{F}'$ is an equivalence of categories, $\mathbf{F}'(\mathcal{E}^{U_{1}}(w))$ is indecomposable.
By condition (\ref{enum:starting prop, support}), we have
\[
\supp \mathbf{F}'(\mathcal{E}^{U_{1}}(w))\subset \bigcup_{x\in A_{2},x\le \Xi(w)}\Fl_{x}.
\]
For each $y \in A_{2}$, set $x = \Xi^{-1}(y)$.
Since $\mathbf{F}'$ is fully faithful and $\mathbf{F}'(\nabla^{U_{1}}(x))\simeq \nabla^{U_{2}}(y)$, we have
\[
\dim\Hom_{D^{b}_{(I)}(U_{2})}(\mathbf{F}'(\mathcal{E}^{U_{1}}(w)),\nabla^{U_{2}}(y)[k]) = \dim\Hom_{D^{b}_{(I)}(U_{1})}(\mathcal{E}^{U_{1}}(w),\nabla^{U_{1}}(x)[k]).
\]
This is zero if $k\not\equiv \ell(x) - \ell(w)\pmod{2}$.
By the same argument, 
\[
\dim\Hom_{D^{b}_{(I)}(U_{2})}(\Delta^{U_{2}}(y),\mathbf{F}'(\mathcal{E}^{U_{1}}(w))[k]) = \dim\Hom_{D^{b}_{(I)}(U_{1})}(\Delta^{U_{1}}(x),\mathcal{E}^{U_{1}}(w)[k])
\]
is also zero if $k\not\equiv \ell(x) - \ell(w)\pmod{2}$.
Since $\ell(y) - \ell(\Xi(w)) = \ell(x) - \ell(w)$ by condition (\ref{enum:starting prop, length}), this implies that $\mathbf{F}'(\mathcal{E}^{U_{1}}(w))$ is a parity complex.
Moreover, if $y = \Xi(w)$, this is non-zero only when $k = 0$ and if $k = 0$, then the dimension is one.
Therefore, $\mathbf{F}'(\mathcal{E}^{U_{1}}(w))\simeq \mathcal{E}^{U_{2}}(\Xi(w))$.
\end{proof}

In the situation of Proposition~\ref{prop:starting proposition}, we have ${}^{p}h_{x,w}(v) = {}^{p}h_{\Xi(x),\Xi(w)}(v)$ for $x,w\in A_{1}$.
In the rest of this paper, we will construct a functor $\mathbf{F}$ using the theory of central sheaves~\cite{AcharRiche-CentralSheaves}.

\subsection{Central sheaves and Wakimoto filtration}
Let $\Gr = LG/L^{+}G$ be the affine Grassmannian and $\Perv_{L^{+}G}(\Gr)$ be the category of $L^{+}G$-equivariant perverse sheaves on $\Gr$.
We have the geometric Satake equivalence $\Sat\colon \Perv_{L^{+}G}(\Gr)\simeq \Rep(G^{\vee})$ where $G^{\vee}$ is the dual group of $G$ over $\Coeff$ and $\Rep(G^{\vee})$ is the category of finite-dimensional algebraic representations of $G^{\vee}$.

Let $D^{b}_{L^{+}G}(\Gr)$ be the $L^{+}G$-equivariant derived category on $\Gr$ and $D_{I}^{b}(\Fl)$ the $I$-equivariant derived category on $\Fl$.
Then Achar-Riche~\cite[2.4.5]{AcharRiche-CentralSheaves} define the central sheaf functor $\functorZ\colon D^{b}_{L^{+}G}(\Gr)\to D^{b}_{I}(\Fl)$.
For each $V\in \Rep(G^{\vee})$, the object $\functorZ(\Sat^{-1}(V))$ is filtered by Wakimoto sheaves defined as follows.
We fix an open Weyl chamber $\mathcal{C}\subset X^{\vee}\otimes_{\Z}\R$ and set $X^{\vee}_{\mathcal{C}} = X^{\vee}\cap \overline{\mathcal{C}}$ where $\overline{\mathcal{C}}$ is the closure of $\mathcal{C}$.
Let $\lambda\in X^{\vee}$ and take $\mu\in X^{\vee}_{\mathcal{C}}$ such that $\mu - \lambda\in X^{\vee}_{\mathcal{C}}$.
Then the Wakimoto sheaf $J_{\lambda}^{\mathcal{C}}\in D^{b}_{I}(\Fl)$ is defined by $J_{\lambda}^{\mathcal{C}} = \nabla_{I}^{\Fl}(t(\mu))\star \Delta_{I}^{\Fl}(t(\lambda - \mu))$ where $\Delta_{I}^{\Fl}(t(\lambda - \mu))$ and $\nabla_{I}^{\Fl}(t(\mu))$ are the standard and costandard objects in $D^{b}_{I}(\Fl)$, respectively, and $\star$ is the convolution product on $D^{b}_{I}(\Fl)$.
As in \cite[4.2.1]{AcharRiche-CentralSheaves}, this does not depend on $\mu$.

Let $\mathcal{C}_{+}$ be the dominant Weyl chamber.
For each $V\in \Rep(G^{\vee})$, the object $\functorZ(\Sat^{-1}(V))$ has a filtration whose graded pieces are Wakimoto sheaves.
Moreover, for each $\nu\in X^{\vee}$, the multiplicity of $J_{\nu}^{\mathcal{C}}$ in $\functorZ(\Sat^{-1}(V))$ is equal to $\dim V_{\nu}$ where $V_{\nu}$ is the $\nu$-weight space of $V$~\cite[Lemma~4.8.1]{AcharRiche-CentralSheaves}.

An element $\lambda$ in $X^{\vee}$ is called dominant (resp.\ anti-dominant) if $\langle \alpha,\lambda\rangle \ge 0$ (resp.\ $\langle \alpha,\lambda\rangle \le 0$) for all $\alpha\in \Phi^{+}$.
Let $X_{+}^{\vee}$ and $X_{-}^{\vee}$ be the sets of dominant and anti-dominant elements in $X^{\vee}$, respectively.
For $\eta\in X^{\vee}_{-}$, let $L(\eta)$ be the irreducible representation of $G^{\vee}$ with lowest weight $\eta$ and for $r\in \Z_{>0}$, let $L(\eta)^{[r]}$ be the $r$-th Frobenius twist of $L(\eta)$.
The functor we will use is $\mathcal{F}\mapsto \mathcal{F}\star \functorZ(\Sat^{-1}(L(\eta)^{[r]}))$ for some $\eta\in X^{\vee}_{-}$ and $r\in \Z_{>0}$.
Here, $\star$ is the convolution product $D^{b}_{(I)}(\Fl)\times D^{b}_{I}(\Fl)\to D^{b}_{(I)}(\Fl)$.
The filtration in condition (\ref{enum:starting prop, standard objects}) of Proposition~\ref{prop:starting proposition} comes from the Wakimoto filtration.
That is, its graded pieces are of the form $\Delta^{\Fl}(w)\star J^{\mathcal{C}}_{\nu}$.
We analyze the object $\Delta^{\Fl}(w)\star J^{\mathcal{C}}_{\nu}$.
To describe this, we need the decomposition in the following lemma.
Let $\rho = (1/2)\sum_{\alpha\in\Phi^{+}}\alpha$ be the half sum of positive roots.
For $\lambda\in X^{\vee}$, let $\Stab_{W}(\lambda) = \{w\in W\mid w(\lambda) = \lambda\}$ be the stabilizer of $\lambda$ in $W$.
Note that, if $\lambda$ is anti-dominant, then $\Stab_{W}(\lambda)$ is a parabolic subgroup, i.e., generated by a subset of simple reflections.
\begin{lem}\label{lem:anti-dominant decomposition}
Each $x\in \widetilde{W}$ has a unique decomposition $x = u_{L,x}t(\lambda_{x})u_{R,x}$ where $u_{L,x},u_{R,x}\in W$, $\lambda_{x}\in X^{\vee}_{-}$ and $u_{L,x}$ is minimal in $u_{L,x}\Stab_{W}(\lambda_{x})$.
We have
\[
\ell(x) = -\langle 2\rho,\lambda_{x}\rangle  - \ell(u_{L,x}) + \ell(u_{R,x}).
\]
\end{lem}
\begin{proof}
Any element $x$ is written as $x = wt(\lambda)$ and there exists $w'\in W$ such that $w'(\lambda)\in X^{\vee}_{-}$.
Then we have $x = w(w')^{-1}t(w'(\lambda))w'$.
Decompose $w(w')^{-1} = w_{1}w_{2}$ where $w_{1}$ is the minimal element in $w(w')^{-1}\Stab_{W}(w'(\lambda))$ and $w_{2}\in \Stab_{W}(w'(\lambda))$.
Then we have $x = w_{1}t(w'(\lambda))w_{2}w'$.
Therefore, by putting $u_{L,x} = w_{1}$, $\lambda_{x} = w'(\lambda)$ and $u_{R,x} = w_{2}w'$, we have the desired decomposition.

We prove the uniqueness.
Let $x = u_{L,x}t(\lambda_{x})u_{R,x} = u'_{L,x}t(\lambda'_{x})u'_{R,x}$ be two decompositions.
Then $t(u_{L,x}(\lambda_{x}))u_{L,x}u_{R,x} = t(u'_{L,x}(\lambda'_{x}))u'_{L,x}u'_{R,x}$.
Hence, $u_{L,x}(\lambda_{x}) = u'_{L,x}(\lambda'_{x})$ and $u_{L,x}u_{R,x} = u'_{L,x}u'_{R,x}$.
Since $\lambda_{x},\lambda'_{x}$ are anti-dominant, $\lambda_{x} = \lambda'_{x}$ and $u_{L,x}(\lambda_{x}) = u'_{L,x}(\lambda_{x})$.
Hence, $u_{L,x}\in u'_{L,x}\Stab_{W}(\lambda_{x})$.
Since $u_{L,x},u'_{L,x}$ are minimal in their $\Stab_{W}(\lambda_{x})$-cosets, $u_{L,x} = u'_{L,x}$ and hence $u_{R,x} = u'_{R,x}$.

We prove the formula for $\ell(x)$.
By $x = t(u_{L,x}(\lambda_{x}))u_{L,x}u_{R,x}$ and the length formula~\eqref{eq:length formula}, the length $\ell(x)$ is the sum of the following:
\begin{enumerate}
\item $-\langle \alpha,u_{L,x}(\lambda_{x})\rangle$ for $\alpha\in\Phi^{+}$ such that $u_{R,x}^{-1}u_{L,x}^{-1}(\alpha)\in \Phi^{+}$ and $u_{L,x}^{-1}(\alpha) \in \Phi^{+}$.
\item $\langle \alpha,u_{L,x}(\lambda_{x})\rangle$ for $\alpha\in\Phi^{+}$ such that $u_{R,x}^{-1}u_{L,x}^{-1}(\alpha)\in \Phi^{+}$ and $u_{L,x}^{-1}(\alpha) \in \Phi^{-}$.
\item $-\langle \alpha,u_{L,x}(\lambda_{x})\rangle + 1$ for $\alpha\in\Phi^{+}$ such that $u_{R,x}^{-1}u_{L,x}^{-1}(\alpha)\in \Phi^{-}$ and $u_{L,x}^{-1}(\alpha) \in \Phi^{+}$.
\item $\langle \alpha,u_{L,x}(\lambda_{x})\rangle - 1$ for $\alpha\in\Phi^{+}$ such that $u_{R,x}^{-1}u_{L,x}^{-1}(\alpha)\in \Phi^{-}$ and $u_{L,x}^{-1}(\alpha) \in \Phi^{-}$.
\end{enumerate}
For (4), note that $\langle \alpha,u_{L,x}(\lambda_{x})\rangle \ne 0$.
Indeed, if $\langle \alpha,u_{L,x}(\lambda_{x})\rangle = 0$, then $s_{u_{L,x}^{-1}(\alpha)}\in \Stab_{W}(\lambda_{x})$.
Since $u_{L,x}$ is minimal in $u_{L,x}\Stab_{W}(\lambda_{x})$, we have $u_{L,x}s_{u_{L,x}^{-1}(\alpha)} > u_{L,x}$.
As $u_{L,x}^{-1}(\alpha) \in\Phi^{-}$, this implies $\alpha\in\Phi^{-}$.
This is a contradiction and hence $\langle \alpha,u_{L,x}(\lambda_{x})\rangle \ne 0$.

By replacing $\alpha$ with $-\alpha$ in (2) and (4), the length $\ell(x)$ is
\begin{multline*}
-\sum_{u_{L,x}^{-1}(\alpha)\in\Phi^{+}}\langle \alpha,u_{L,x}(\lambda_{x})\rangle\\
+ \#(\Phi^{+}\cap u_{L,x}u_{R,x}\Phi^{-}\cap u_{L,x}\Phi^{+})
- \#(\Phi^{-}\cap u_{L,x}u_{R,x}\Phi^{+}\cap u_{L,x}\Phi^{+}).
\end{multline*}
By replacing $u_{L,x}^{-1}(\alpha)$ with $\alpha$, the first term is $-\sum_{\alpha\in\Phi^{+}}\langle \alpha,\lambda_{x}\rangle = -\langle 2\rho,\lambda_{x}\rangle$.
The second term is
\begin{align*}
& \#u_{L,x}(u_{R,x}\Phi^{-}\cap \Phi^{+}) - \#(\Phi^{-}\cap u_{L,x}u_{R,x}\Phi^{-}\cap u_{L,x}\Phi^{+})\\
& = \ell(u_{R,x}) - \#(\Phi^{-}\cap u_{L,x}u_{R,x}\Phi^{-}\cap u_{L,x}\Phi^{+})
\end{align*}
and the third term is
\begin{align*}
& -\#(\Phi^{-}\cap u_{L,x}\Phi^{+}) + \#(\Phi^{-}\cap u_{L,x}u_{R,x}\Phi^{-}\cap u_{L,x}\Phi^{+})\\
& = -\ell(u_{L,x}) + \#(\Phi^{-}\cap u_{L,x}u_{R,x}\Phi^{-}\cap u_{L,x}\Phi^{+}).
\end{align*}
We get the claim for the length in the lemma.
\end{proof}

We say that $\lambda\in X^{\vee}$ is regular if $\langle \alpha,\lambda\rangle\ne 0$ for any $\alpha\in\Phi$.
Let $X^{\vee}_{--}$ be the set of regular anti-dominant elements in $X^{\vee}$.

For $\mu\in X^{\vee}$ and $x\in \widetilde{W}$, we define $\Xi_{\mu}(x) = u_{L,x}t(\lambda_{x} + \mu)u_{R,x}$ where $x = u_{L,x}t(\lambda_{x})u_{R,x}$ is the decomposition in Lemma~\ref{lem:anti-dominant decomposition}.
Then we have
\begin{equation}\label{eq:another expression of Xi}
\Xi_{\mu}(x) = t(u_{L,x}(\mu))x = xt(u_{R,x}^{-1}(\mu)).
\end{equation}
If $\lambda_{x} + \mu\in X^{\vee}_{--}$, then $\Stab_{W}(\lambda_{x} + \mu)$ is trivial and hence $\Xi_{\mu}(x) = u_{L,x}t(\lambda_{x} + \mu)u_{R,x}$ is the decomposition in Lemma~\ref{lem:anti-dominant decomposition}.
Therefore, we have
\begin{equation}\label{eq:length of Xi}
\ell(\Xi_{\mu}(x)) = \ell(x) - \langle 2\rho,\mu\rangle.
\end{equation}

\begin{lem}\label{lem:convolution with Wakimoto sheaves for std}
Let $x\in \widetilde{W}$ and $\nu\in X^{\vee}$.
We decompose $x = u_{L,x}t(\lambda_{x})u_{R,x}$ as in Lemma~\ref{lem:anti-dominant decomposition}.
If there exists $\mu \in X^{\vee}_{+}$ such that $\lambda_{x} + \mu\in X^{\vee}_{--}$ and $\nu - \mu\in X_{-}^{\vee}$, then $\Delta^{\Fl}(x)\star J_{u_{R,x}^{-1}(\nu)}^{u_{R,x}^{-1}(\mathcal{C}_{+})}\simeq \Delta^{\Fl}(u_{L,x}t(\lambda_{x} + \nu)u_{R,x})$.
\end{lem}
\begin{proof}
Take $\mu$ as in the lemma.
Then $u_{R,x}^{-1}(\mu),u_{R,x}^{-1}(\mu - \nu) \in X^{\vee}_{u_{R,x}^{-1}(\mathcal{C}_{+})}$ and hence $J_{u_{R,x}^{-1}(\nu)}^{u_{R,x}^{-1}(\mathcal{C}_{+})} = \nabla_{I}^{\Fl}(t(u_{R,x}^{-1}(\mu)))\star \Delta_{I}^{\Fl}(t(u_{R,x}^{-1}(\nu - \mu)))$.

By \eqref{eq:another expression of Xi}, we have $\Xi_{\mu}(x) = xt(u_{R,x}^{-1}(\mu))$ and $\Xi_{\nu}(x) = \Xi_{\mu}(x)t(u_{R,x}^{-1}(\nu - \mu))$.
Hence, by \cite[Lemma~4.1.4 (1)(3)]{AcharRiche-CentralSheaves}, it is sufficient to prove that $\ell(\Xi_{\mu}(x)) = \ell(x) - \ell(t(u_{R,x}^{-1}(\mu)))$ and $\ell(\Xi_{\nu}(x)) = \ell(\Xi_{\mu}(x)) + \ell(t(u_{R,x}^{-1}(\nu - \mu)))$.
Since $\lambda_{x} + \mu,\lambda_{x} + \nu\in X^{\vee}_{--}$, these follow from \eqref{eq:length of Xi} and the length formula~\eqref{eq:length formula}.
\end{proof}

Let $\mathcal{C}_{-}$ be the anti-dominant Weyl chamber.

\begin{lem}\label{lem:convolution with Wakimoto sheaves for costd}
Let $x\in \widetilde{W}$ and $\nu\in X^{\vee}$.
We decompose $x = u_{L,x}t(\lambda_{x})u_{R,x}$ as in Lemma~\ref{lem:anti-dominant decomposition}.
If $\lambda_{x} + \nu\in X^{\vee}_{--}$, then $\nabla^{\Fl}(x)\star J_{u_{R,x}^{-1}(\nu)}^{u_{R,x}^{-1}(\mathcal{C}_{-})}\simeq \nabla^{\Fl}(u_{L,x}t(\lambda_{x} + \nu)u_{R,x})$.
\end{lem}
\begin{proof}
Take $\mu\in X^{\vee}_{--}$ such that $\nu - \mu\in X^{\vee}_{+}$.
Then $J_{u_{R,x}^{-1}(\nu)}^{u_{R,x}^{-1}(\mathcal{C}_{-})} = \nabla_{I}^{\Fl}(t(u_{R,x}^{-1}(\mu)))\star \Delta_{I}^{\Fl}(t(u_{R,x}^{-1}(\nu - \mu)))$.
By \eqref{eq:another expression of Xi} and \cite[Lemma~4.1.4]{AcharRiche-CentralSheaves}, it is sufficient to prove that $\ell(\Xi_{\mu}(x)) = \ell(x) + \ell(t(u_{R,x}^{-1}(\mu)))$ and $\ell(\Xi_{\nu}(x)) = \ell(\Xi_{\mu}(x)) - \ell(t(u_{R,x}^{-1}(\nu - \mu)))$.
Since $\lambda_{x} + \mu,\lambda_{x} + \nu\in X^{\vee}_{--}$, these follow from \eqref{eq:length of Xi} and the length formula~\eqref{eq:length formula}.
\end{proof}

\subsection{Comparison as ordered sets}
To use Proposition~\ref{prop:starting proposition}, we need to prove that $\Xi_{\mu}$ preserves the Bruhat order in some area.
Recall that $x \le y$ if and only if there exists a sequence $x = x_{n} < x_{n - 1} < \cdots < x_{0} = y$ and $(\alpha_{i},k_{i})\in \Phi_{\aff}^{+}$ such that $x_{i} = x_{i - 1}s_{(\alpha_{i},k_{i})}$ and $\ell(x_{i}) < \ell(x_{i - 1})$.
We first analyze each step.

Set $C_{\Phi} = \max_{\alpha,\beta\in\Phi}\lvert\langle\alpha,\beta^{\vee}\rangle\rvert$.
For $\lambda\in X^{\vee}$, we set $N(\lambda) = \max_{\alpha\in\Phi^{+}}\langle \alpha,\lambda\rangle$.
We note that $\lambda\in X^{\vee}_{-}$ (resp.\ $\lambda\in X^{\vee}_{--}$) if and only if $N(\lambda)\le 0$ (resp.\ $N(\lambda) < 0$).
For $x\in \widetilde{W}$ with the decomposition $x = u_{L,x}t(\lambda_{x})u_{R,x}$ in Lemma~\ref{lem:anti-dominant decomposition}, we set $N(x) = N(\lambda_{x})$.

\begin{prop}\label{prop:estimate of anti-dominant part, for one reflection}
Let $x = u_{L,x}t(\lambda_{x})u_{R,x}$ be the decomposition in Lemma~\ref{lem:anti-dominant decomposition} of $x\in \widetilde{W}$ and $(\alpha,k)\in \Phi_{\aff}^{+}$ such that $xs_{(\alpha,k)} < x$.
Then $0\le k\le \langle u_{R,x}(\alpha),\lambda_{x}\rangle$.
If $\lambda_{x}$ is regular, then $u_{R,x}(\alpha)\in \Phi^{-}$.

Moreover, assuming $N(x) < -((\ell(x) - \ell(xs_{(\alpha,k)}))/2 + \#\Phi^{+})C_{\Phi}$, we have the following.
Define $k'$ by $k' = \min(k,\langle u_{R,x}(\alpha),\lambda_{x}\rangle - k)$.
\begin{enumerate}
\item The following is the decomposition in Lemma~\ref{lem:anti-dominant decomposition} for $xs_{(\alpha,k)}$.
\begin{enumerate}
\item If $k' = k$, then
\[
xs_{(\alpha,k)} = u_{L,x}t(\lambda_{x} - k u_{R,x}(\alpha^{\vee}))u_{R,x}s_{\alpha}.
\]
\item If $k' = \langle u_{R,x}(\alpha),\lambda_{x}\rangle - k$, then
\[
xs_{(\alpha,k)} = u_{L,x}s_{u_{R,x}(\alpha)}t(\lambda_{x} - k'u_{R,x}(\alpha^{\vee}))u_{R,x}.
\]
\end{enumerate}
\item 
We have $k'\le \ell(x) - \ell(xs_{(\alpha,k)})$.
\end{enumerate}
\end{prop}
\begin{proof}
Since $(\alpha,k)\in\Phi^{+}_{\aff}$, we have $k\ge 0$.
By $xs_{(\alpha,k)} < x$, we have
\[
x(\alpha,k) = (u_{L,x}u_{R,x}(\alpha),k - \langle u_{R,x}(\alpha),\lambda_{x}\rangle)\in \Phi_{\aff}^{-}.
\]
Hence, $k - \langle u_{R,x}(\alpha),\lambda_{x}\rangle \le 0$.
Therefore, $0\le k\le \langle u_{R,x}(\alpha),\lambda_{x}\rangle$.
If $\lambda_{x}$ is regular anti-dominant, then $\langle u_{R,x}(\alpha),\lambda_{x}\rangle\ge 0$ implies that $u_{R,x}(\alpha)\in \Phi^{-}$.

First, we prove $k'\le (\ell(x) - \ell(xs_{(\alpha,k)}))/2 + \#\Phi^{+}$.
Since $x = t(u_{L,x}(\lambda_{x}))u_{L,x}u_{R,x}$, we have 
\[
\ell(x) \ge \ell(t(u_{L,x}(\lambda_{x}))) - \ell(u_{L,x}u_{R,x}) = \ell(t(\lambda_{x})) - \ell(u_{L,x}u_{R,x}).
\]
We have $\ell(w)\le \#\Phi^{+}$ for $w\in W$.
Hence, $\ell(x) \ge \ell(t(\lambda_{x})) - \#\Phi^{+}$.
Similarly, $\ell(xs_{(\alpha,k)}) \le \ell(t(\lambda_{x} - k' u_{R,x}(\alpha^{\vee}))) + \#\Phi^{+}$.
Therefore,
\[
\ell(x) - \ell(xs_{(\alpha,k)}) \ge \ell(t(\lambda_{x})) - \ell(t(\lambda_{x} - k' u_{R,x}(\alpha^{\vee}))) - 2\#\Phi^{+}.
\]

We prove that $\ell(t(\lambda_{x})) - \ell(t(\lambda_{x} - k' u_{R,x}(\alpha^{\vee})))\ge 2k'$ using $k'\le \langle u_{R,x}(\alpha),\lambda_{x}\rangle/2$.
Set $\gamma = u_{R,x}(\alpha)$ to simplify the notation.
Our claim is $\ell(t(\lambda)) - \ell(t(\lambda - k'\gamma^{\vee})) \ge 2k'$ if $\lambda$ is anti-dominant, $\gamma\in\Phi^{-}$ and $0\le k'\le \langle \gamma,\lambda\rangle/2$.

By \eqref{eq:length formula}, we have
\begin{align*}
\ell(t(\lambda)) & = \sum_{\beta\in\Phi^{+}}\lvert \langle\beta,\lambda\rangle\rvert\\
& = \frac{1}{2}\sum_{\beta\in\Phi}\lvert \langle\beta,\lambda\rangle\rvert\\
& = \lvert \langle\gamma,\lambda\rangle\rvert + \frac{1}{4}\sum_{\beta\in\Phi\setminus\{\gamma,-\gamma\}}(\lvert \langle\beta,\lambda\rangle\rvert + \lvert \langle s_{\gamma}(\beta),\lambda\rangle\rvert)
\end{align*}
and a similar formula for $\ell(t(\lambda - k'\gamma^{\vee}))$.
For the first term, we have 
\[
\lvert\langle \gamma,\lambda - k' \gamma^{\vee}\rangle\rvert = \lvert\langle \gamma,\lambda\rangle - 2k'\rvert = \lvert\langle \gamma,\lambda\rangle\rvert - 2k'
\]
by $k'\le \langle \gamma,\lambda\rangle/2$.
For any other $\beta$, by the assumption on $k'$, $\langle\beta,\lambda - k'\gamma^{\vee}\rangle$ and $\langle \beta,\lambda - (\langle \gamma,\lambda\rangle - k')\gamma^{\vee}\rangle = \langle s_{\gamma}(\beta),\lambda - k'\gamma^{\vee}\rangle$ are between $\langle \beta,\lambda\rangle$ and $\langle \beta,\lambda - \langle \gamma,\lambda\rangle\gamma^{\vee}\rangle = \langle s_{\gamma}(\beta),\lambda\rangle$.
In general, for real numbers $a,b,c,d$ such that $c,d$ are between $a$ and $b$ and $a + b = c + d$, we have $\lvert c\rvert + \lvert d\rvert \le \lvert a\rvert + \lvert b\rvert$.
Hence,
\[
\lvert \langle s_{\gamma}(\beta),\lambda - k'\gamma^{\vee}\rangle\rvert + \lvert \langle \beta,\lambda - k'\gamma^{\vee}\rangle\rvert \le \lvert \langle s_{\gamma}(\beta),\lambda\rangle\rvert + \lvert \langle \beta,\lambda\rangle\rvert.
\]
This gives our claim.
Therefore, we have $\ell(x) - \ell(xs_{(\alpha,k)}) \ge 2k' - 2\#\Phi^{+}$, which implies $k'\le (\ell(x) - \ell(xs_{(\alpha,k)}))/2 + \#\Phi^{+}$.

This inequality implies (1).
Indeed, the equalities in (1) are obtained by direct calculation.
Hence, it is sufficient to prove that $\lambda_{x} - k'u_{R,x}(\alpha^{\vee})\in X^{\vee}_{--}$.
Let $\beta\in\Phi^{+}$.
Since $\langle \beta,\lambda_{x}\rangle \le N(x)$, we have 
\[
\langle \beta,\lambda_{x} - k'u_{R,x}(\alpha^{\vee})\rangle \le N(x) - k'\langle \beta,u_{R,x}(\alpha^{\vee})\rangle.
\]
We have $\langle \beta,u_{R,x}(\alpha^{\vee})\rangle \ge -C_{\Phi}$ by the definition of $C_{\Phi}$.
Hence, 
\[
\langle \beta,\lambda_{x} - k'u_{R,x}(\alpha^{\vee})\rangle \le N(x) + k'C_{\Phi}.
\]
By the assumption on $N(x)$ and $k'\le (\ell(x) - \ell(xs_{(\alpha,k)}))/2 + \#\Phi^{+}$, we have
\[
N(x) + k'C_{\Phi} < 0.
\]

We prove (2).
If $k' = 0$, then it is obvious.
We assume $k' > 0$ in the rest of the proof.

Assume that $k' = k$.
Then $k\le \langle u_{R,x}(\alpha),\lambda_{x}\rangle/2$.
Since $k\ge 1$, we have $\langle u_{R,x}(\alpha),\lambda_{x}\rangle \ge 2$.
Therefore, $x(\alpha,1) = (u_{L,x}u_{R,x}(\alpha),1 - \langle u_{R,x}(\alpha),\lambda_{x}\rangle)\in \Phi_{\aff}^{-}$.
Hence, $xs_{(\alpha,1)} < x$.
We also note that $xs_{(\alpha,1)} = u_{L,x}t(\lambda_{x} - u_{R,x}(\alpha^{\vee}))u_{R,x}s_{\alpha}$ is the decomposition in Lemma~\ref{lem:anti-dominant decomposition}.
To see this, it is sufficient to prove that $\lambda_{x} - u_{R,x}(\alpha^{\vee})\in X^{\vee}_{--}$.
Since $\lambda_{x},\lambda_{x} - ku_{R,x}(\alpha^{\vee})\in X^{\vee}_{--}$ and $\lambda_{x} - u_{R,x}(\alpha^{\vee})$ is between these elements, we have $\lambda_{x} - u_{R,x}(\alpha^{\vee})\in X^{\vee}_{--}$.

If $k' = k$, then by Lemma~\ref{lem:anti-dominant decomposition} and (1), 
\[
\ell(xs_{(\alpha,k)}) = -\langle 2\rho,\lambda_{x} - k u_{R,x}(\alpha^{\vee})\rangle - \ell(u_{L,x}) + \ell(u_{R,x}s_{\alpha})
\]
and
\[
\ell(x) = -\langle 2\rho,\lambda_{x}\rangle - \ell(u_{L,x}) + \ell(u_{R,x}).
\]
Hence, 
\[
\ell(x) - \ell(xs_{(\alpha,k)}) = -k\langle 2\rho,u_{R,x}(\alpha^{\vee})\rangle + \ell(u_{R,x}) - \ell(u_{R,x}s_{\alpha}).
\]
This argument also works for $k = 1$ since $xs_{(\alpha,1)} = u_{L,x}t(\lambda_{x} - u_{R,x}(\alpha^{\vee}))u_{R,x}s_{\alpha}$ is the decomposition in Lemma~\ref{lem:anti-dominant decomposition}.
We have
\[
\ell(x) - \ell(xs_{(\alpha,1)}) = -\langle 2\rho,u_{R,x}(\alpha^{\vee})\rangle + \ell(u_{R,x}) - \ell(u_{R,x}s_{\alpha}).
\]
Therefore,
\[
\ell(x) - \ell(xs_{(\alpha,k)}) = -(k - 1)\langle 2\rho,u_{R,x}(\alpha^{\vee})\rangle + \ell(x) - \ell(xs_{(\alpha,1)}).
\]
Since $\langle 2\rho,u_{R,x}(\alpha^{\vee})\rangle\le -2$ (as $u_{R,x}(\alpha)\in\Phi^{-}$) and $\ell(x) - \ell(xs_{(\alpha,1)})\ge 1$, $\ell(x) - \ell(xs_{(\alpha,k)}) \ge 2(k - 1) + 1 = 2k - 1 \ge k$.
The proof when $k' = \langle u_{R,x}(\alpha),\lambda_{x}\rangle - k$ is similar.
\end{proof}

\begin{prop}\label{prop:Xi_mu preserves order}
Let $x,y\in \widetilde{W}$ such that $x\le y$.
Take the decompositions $x = u_{L,x}t(\lambda_{x})u_{R,x}$, $y = u_{L,y}t(\lambda_{y})u_{R,y}$ in Lemma~\ref{lem:anti-dominant decomposition}.
Assume that $N(y) < -(\ell(y) - \ell(x) + \#\Phi^{+})C_{\Phi}$.
For $\mu\in X^{\vee}$, we have the following.
\begin{enumerate}
\item $N(\lambda_{x} + \mu)\le N(\lambda_{y} + \mu) + (\ell(y) - \ell(x))C_{\Phi}$.
\item If $N(\lambda_{y} + \mu) < -(\ell(y) - \ell(x) + \#\Phi^{+})C_{\Phi}$, then $\Xi_{\mu}(x)\le \Xi_{\mu}(y)$ and $\ell(\Xi_{\mu}(x)) - \ell(x) = \ell(\Xi_{\mu}(y)) - \ell(y)  = -\langle 2\rho,\mu\rangle$.
\end{enumerate}
\end{prop}
\begin{proof}
We prove the proposition by induction on $\ell(y) - \ell(x)$.
The case of $x = y$ is obvious.
We assume $x < y$.
Take $(\alpha,k)\in \Phi_{\aff}^{+}$ such that $y > ys_{(\alpha,k)} \ge x$.
Set $k' = \min(k,\langle u_{R,y}(\alpha),\lambda_{y}\rangle - k)$.
Let $ys_{(\alpha,k)} = u_{L,ys_{(\alpha,k)}}t(\lambda_{ys_{(\alpha,k)}})u_{R,ys_{(\alpha,k)}}$ be the decomposition in Lemma~\ref{lem:anti-dominant decomposition}.
By Proposition~\ref{prop:estimate of anti-dominant part, for one reflection} (1), we have $\lambda_{ys_{(\alpha,k)}} = \lambda_{y} - k'u_{R,y}(\alpha^{\vee})$.
Therefore, for $\beta\in\Phi^{+}$, we have $\langle \beta,\lambda_{ys_{(\alpha,k)}} + \mu\rangle = \langle \beta,\lambda_{y} + \mu\rangle - k'\langle \beta,u_{R,y}(\alpha^{\vee})\rangle \le N(\lambda_{y} + \mu) + k'C_{\Phi}$.
(Note that $\langle \beta,u_{R,y}(\alpha^{\vee})\rangle \ge -C_{\Phi}$ by the definition of $C_{\Phi}$.)
By Proposition~\ref{prop:estimate of anti-dominant part, for one reflection} (2), we have $k'\le \ell(y) - \ell(ys_{(\alpha,k)})$.
Hence, we have 
\begin{equation}\label{eq:order and Phi_mu, estimate of N in one step}
N(\lambda_{ys_{(\alpha,k)}} + \mu) \le N(\lambda_{y} + \mu) + (\ell(y) - \ell(ys_{(\alpha,k)}))C_{\Phi}.
\end{equation}
In particular, by putting $\mu = 0$ and by the assumption on $N(\lambda_{y})$, we have
\[
N(ys_{(\alpha,k)}) \le N(y) + (\ell(y) - \ell(ys_{(\alpha,k)}))C_{\Phi} < -(\ell(ys_{(\alpha,k)}) - \ell(x) + \#\Phi^{+})C_{\Phi}.
\]
By the inductive hypothesis, we have
\[
N(\lambda_{x} + \mu)\le N(\lambda_{ys_{(\alpha,k)}} + \mu) + (\ell(ys_{(\alpha,k)}) - \ell(x))C_{\Phi}.
\]
Combining this with \eqref{eq:order and Phi_mu, estimate of N in one step}, we get (1).

Now assume that $N(\lambda_{y} + \mu) < -(\ell(y) - \ell(x) + \#\Phi^{+})C_{\Phi}$.
In particular, $N(\lambda_{y} + \mu) < 0$ and hence $\lambda_{y} + \mu\in X^{\vee}_{--}$.
Hence, $\Xi_{\mu}(y) = u_{L,y}t(\lambda_{y} + \mu)u_{R,y}$ is the decomposition in Lemma~\ref{lem:anti-dominant decomposition}.
In particular, by Lemma~\ref{lem:anti-dominant decomposition}, we have 
\[
\ell(\Xi_{\mu}(y)) = -\langle 2\rho,\lambda_{y} + \mu\rangle - \ell(u_{L,y}) + \ell(u_{R,y}).
\]
By $\ell(y) = -\langle 2\rho,\lambda_{y}\rangle - \ell(u_{L,y}) + \ell(u_{R,y})$, we have 
\[
\ell(\Xi_{\mu}(y)) - \ell(y) = -\langle 2\rho,\mu\rangle.
\]

We also have 
\[
N(\lambda_{ys_{(\alpha,k)}} + \mu) < -(\ell(ys_{(\alpha,k)}) - \ell(x) + \#\Phi^{+})C_{\Phi} < 0
\]
by \eqref{eq:order and Phi_mu, estimate of N in one step}.
Hence, $\Xi_{\mu}(ys_{(\alpha,k)}) = u_{L,ys_{(\alpha,k)}}t(\lambda_{ys_{(\alpha,k)}} + \mu)u_{R,ys_{(\alpha,k)}}$ is also the decomposition in Lemma~\ref{lem:anti-dominant decomposition} and from this, we get $\ell(\Xi_{\mu}(ys_{(\alpha,k)})) - \ell(ys_{(\alpha,k)}) = -\langle 2\rho,\mu\rangle$.
We also have $\ell(\Xi_{\mu}(x)) - \ell(x) = -\langle 2\rho,\mu\rangle$ and $\Xi_{\mu}(x)\le \Xi_{\mu}(ys_{(\alpha,k)})$ by the inductive hypothesis.

Therefore, to finish the proof, it is sufficient to prove that $\Xi_{\mu}(ys_{(\alpha,k)})\le \Xi_{\mu}(y)$.
We have 
\begin{align*}
\ell(\Xi_{\mu}(y)) - \ell(\Xi_{\mu}(ys_{(\alpha,k)})) & = (\ell(y) - \langle 2\rho,\mu\rangle) - (\ell(ys_{(\alpha,k)}) - \langle 2\rho,\mu\rangle)\\
& = \ell(y) - \ell(ys_{(\alpha,k)}) > 0.
\end{align*}
It is sufficient to prove that $\Xi_{\mu}(ys_{(\alpha,k)}) = \Xi_{\mu}(y)t$ for a certain reflection $t\in \widetilde{W}$.

By Proposition~\ref{prop:estimate of anti-dominant part, for one reflection} (1), we have $u_{L,ys_{(\alpha,k)}} = u_{L,y}$ or $u_{R,ys_{(\alpha,k)}} = u_{R,y}$.
If $u_{L,ys_{(\alpha,k)}} = u_{L,y}$, then, by \eqref{eq:another expression of Xi}, we have
\[
\Xi_{\mu}(ys_{(\alpha,k)}) = t(u_{L,ys_{(\alpha,k)}}(\mu))ys_{(\alpha,k)} = t(u_{L,y}(\mu))ys_{(\alpha,k)} = \Xi_{\mu}(y)s_{(\alpha,k)}.
\]
If $u_{R,ys_{(\alpha,k)}} = u_{R,y}$, then, by \eqref{eq:another expression of Xi}, we have
\begin{align*}
\Xi_{\mu}(ys_{(\alpha,k)}) & = ys_{(\alpha,k)}t(u_{R,ys_{(\alpha,k)}}^{-1}(\mu)) = ys_{(\alpha,k)}t(u_{R,y}^{-1}(\mu))\\
& = yt(u_{R,y}^{-1}(\mu))s_{t(-u_{R,y}^{-1}(\mu))(\alpha,k)} = \Xi_{\mu}(y)s_{t(-u_{R,y}^{-1}(\mu))(\alpha,k)}.
\end{align*}
Hence, $t$ exists.
\end{proof}

We use the following corollary in the proof of Theorem~\ref{thm:main theorem}.
\begin{cor}\label{cor:isom as ordered sets,, used for the proof of main theorem}
Let $x \in t(X_{-}^{\vee})W$, $\mu \in X^{\vee}$ and $A\subset \{y\in \widetilde{W}\mid y\le x\}$ a subset of $\widetilde{W}$.
We take $\lambda_{x}\in X^{\vee}_{-}$ and $u_{R,x} \in W$ such that $x = t(\lambda_{x})u_{R,x}$.
Let $d = \max_{y\in A}(\ell(x) - \ell(y))$ and assume that 
\[
\text{$N(\lambda_{x}) < -(d + \#\Phi^{+})C_{\Phi}$ and $N(\lambda_{x} + \mu) < -(d + \#\Phi^{+})C_{\Phi}$}.
\]
Then $\Xi_{\mu}\colon A\to \Xi_{\mu}(A)$ is an isomorphism of ordered sets and $\ell(\Xi_{\mu}(y)) - \ell(y) = -\langle 2\rho,\mu\rangle$ for any $y\in A$.
\end{cor}
\begin{proof}
Let $y\in A$.
Then $y\le x$.
By Proposition~\ref{prop:Xi_mu preserves order} (1), we have 
\[
N(\lambda_{y}) \le N(\lambda_{x}) + (\ell(x) - \ell(y))C_{\Phi} < -(d - (\ell(x) - \ell(y)) + \#\Phi^{+})C_{\Phi}.
\]
If $z\in A$, then $d\ge \ell(x) - \ell(z)$ by the definition of $d$.
Hence,
\[
N(\lambda_{y}) < -(\ell(y) - \ell(z) + \#\Phi^{+})C_{\Phi}.
\]
Similarly, we have
\[
N(\lambda_{y} + \mu) < -(\ell(y) - \ell(z) + \#\Phi^{+})C_{\Phi}.
\]
By Proposition~\ref{prop:Xi_mu preserves order} (2), if $z\le y$, then $\Xi_{\mu}(z)\le \Xi_{\mu}(y)$ and $\ell(\Xi_{\mu}(y)) - \ell(y) = \ell(\Xi_{\mu}(z)) - \ell(z) = -\langle 2\rho,\mu\rangle$.
Therefore, $\Xi_{\mu}$ preserves the order.
By applying this to $-\mu$, the inverse map $\Xi_{-\mu}$ also preserves the order.
We get the corollary.
\end{proof}

\subsection{Proof of Theorem~\ref{thm:main theorem}}
The following lemma is well-known.
We give a proof for the sake of completeness.

\begin{lem}\label{lem:generic Bruhat order}
Let $x,y\in \widetilde{W}$.
The following do not depend on $\lambda$ if $\lambda$ is sufficiently anti-dominant:
\begin{enumerate}
\item The difference $\ell(t(\lambda)x) - \ell(t(\lambda)y)$.
\item The Bruhat order $t(\lambda)x \le t(\lambda)y$.
\end{enumerate}
\end{lem}

\begin{proof}
We prove (1).
Let $x = t(\mu_{x})u_{x}$ and $y= t(\mu_{y})u_{y}$ where $\mu_{x},\mu_{y}\in X^{\vee}$ and $u_{x},u_{y}\in W$.
Then for sufficiently anti-dominant $\lambda$, the decompositions $t(\lambda)x = t(\lambda + \mu_{x})u_{x}$ and $t(\lambda)y = t(\lambda + \mu_{y})u_{y}$ are the decompositions in Lemma~\ref{lem:anti-dominant decomposition}.
Hence, by Lemma~\ref{lem:anti-dominant decomposition}, we have
\begin{align*}
\ell(t(\lambda)x) - \ell(t(\lambda)y) & = -\langle 2\rho,\lambda + \mu_{x}\rangle + \ell(u_{x}) + \langle 2\rho,\lambda + \mu_{y}\rangle - \ell(u_{y})\\
& = \langle 2\rho,\mu_{y} - \mu_{x}\rangle + \ell(u_{x}) - \ell(u_{y}).
\end{align*}
This does not depend on $\lambda$.

We prove (2).
Let $d = \ell(t(\lambda)y) - \ell(t(\lambda)x)$ for sufficiently anti-dominant $\lambda$.
Take $N > 0$ such that $N(\lambda) < -N$ implies 
\[
\text{$N(\lambda + \mu_{x}) < 0$ and $N(\lambda + \mu_{y}) < -(\lvert d\rvert + \#\Phi^{+})C_{\Phi}$}.
\]
Let $\lambda_{1},\lambda_{2}\in X^{\vee}$ such that $N(\lambda_{1}),N(\lambda_{2}) < -N$ and assume that $t(\lambda_{1})x\le t(\lambda_{1})y$.
We prove $t(\lambda_{2})x\le t(\lambda_{2})y$.
Put $\mu = \lambda_{2} - \lambda_{1}$.
The decomposition $t(\lambda_{1})y = t(\lambda_{1} + \mu_{y})u_{y}$ is the decomposition in Lemma~\ref{lem:anti-dominant decomposition}.
We have
\[
N(\lambda_{1} + \mu_{y}) < -(\lvert d\rvert + \#\Phi^{+})C_{\Phi} = -(\ell(t(\lambda_{1})y) - \ell(t(\lambda_{1})x) + \#\Phi^{+})C_{\Phi}
\]
and
\[
N(\lambda_{1} + \mu_{y} + \mu) = N(\lambda_{2} + \mu_{y}) < -(\ell(t(\lambda_{1})y) - \ell(t(\lambda_{1})x) + \#\Phi^{+})C_{\Phi}.
\]
Hence, $\Xi_{\mu}(t(\lambda_{1})x)\le \Xi_{\mu}(t(\lambda_{1})y)$ by Proposition~\ref{prop:Xi_mu preserves order} (2).
Since $\Xi_{\mu}(t(\lambda_{1})x) = t(\lambda_{2})x$ and $\Xi_{\mu}(t(\lambda_{1})y) = t(\lambda_{2})y$, we have $t(\lambda_{2})x\le t(\lambda_{2})y$.
\end{proof}

In the rest of this subsection, fix $x,y\in \widetilde{W}$  and set $d = \ell(t(\lambda)y) - \ell(t(\lambda)x)$ for sufficiently anti-dominant $\lambda$.
If $t(\lambda)x\not\le t(\lambda)y$, then ${}^{p}h_{t(\lambda)x,t(\lambda)y} = 0$ for sufficiently anti-dominant $\lambda$ and Theorem~\ref{thm:main theorem} is obvious.
Hence, in the rest of this subsection, we assume that $t(\lambda)x\le t(\lambda)y$ for sufficiently anti-dominant $\lambda$.
(Hence, $d\ge 0$.)
Assume that $r\in\Z_{>0}$ satisfies $2p^{r} > d$.

We first state a lemma which is in fact equivalent to Theorem~\ref{thm:main theorem}.
\begin{lem}\label{lem:equivalent to main thm}
Let $\eta\in X^{\vee}_{-}$.
For sufficiently anti-dominant $\lambda\in X^{\vee}$, we have ${}^{p}h_{t(\lambda)x,t(\lambda)y} = {}^{p}h_{t(\lambda + p^{r}\eta)x,t(\lambda + p^{r}\eta)y}$.
\end{lem}

To prove that this is equivalent to Theorem~\ref{thm:main theorem}, we need one lemma.
\begin{lem}\label{lem:Existence of basis in open cone}
Let $L$ be a free $\Z$-module of finite rank and $\mathcal{C}\subset L\otimes_{\Z}\R$ be a non-empty open set which is closed under multiplication by $\R_{>0}$.
Then there exists a basis of $L$ which is contained in $\mathcal{C}$.
\end{lem}
\begin{proof}
If $L = 0$, then the lemma is obvious.
We assume $L\ne 0$.
Since $\mathcal{C}$ is non-empty and open, we have $\Q L\cap \mathcal{C}\ne\emptyset$.
As $\mathcal{C}$ is closed under multiplication by $\R_{>0}$, we have $L\cap \mathcal{C}\ne\emptyset$.
Take $e_{1}\in L\cap \mathcal{C}$ which is not divisible by any integer $m > 1$ in $L$.
Then $L/\Z e_{1}$ is torsion-free, hence free.
Let $f_{2},\ldots,f_{n}\in L$ such that $e_{1},f_{2},\ldots,f_{n}$ is a basis of $L$.
Since $\mathcal{C}$ is open and contains $e_{1}$, for a sufficiently large $m\in \Z_{>0}$, we have $e_{1} + m^{-1}f_{i}\in \mathcal{C}$ for any $i$.
Then $f_{i} + me_{1} = m(e_{1} + m^{-1}f_{i})\in \mathcal{C}$ and $e_{1},f_{2} + me_{1},\ldots,f_{n} + me_{1}$ is a basis of $L$.
\end{proof}

\begin{lem}
Lemma~\ref{lem:equivalent to main thm} implies Theorem~\ref{thm:main theorem}.
\end{lem}
\begin{proof}
By Lemma~\ref{lem:Existence of basis in open cone}, there exists a basis $\eta_{1},\ldots,\eta_{n}$ of $X^{\vee}$ such that $\eta_{i}\in \mathcal{C}_{-}$.
Take $N \in\Z_{>0}$ such that if $N(\lambda) < -N$, then ${}^{p}h_{t(\lambda)x,t(\lambda)y} = {}^{p}h_{t(\lambda + p^{r}\eta_{i})x,t(\lambda + p^{r}\eta_{i})y}$ for any $i$.
Now assume that $\lambda,\mu\in X^{\vee}$ satisfy $\lambda - \mu \in p^{r}X^{\vee}$ and both are sufficiently anti-dominant.
We write $\lambda - \mu = p^{r}\sum_{i}a_{i}\eta_{i}$.
Set $I = \{i\mid a_{i} \le 0\}$.
Then $\lambda - \sum_{i\in I}a_{i}p^{r}\eta_{i} = \mu + \sum_{i\notin I}a_{i}p^{r}\eta_{i}$.
Since $\eta_{i}$ is anti-dominant, we have $N(\lambda + \sum_{i}b_{i}p^{r}\eta_{i}) < -N$ for $b_{i}\in\Z_{\ge 0}$.
Hence, by repeated use of Lemma~\ref{lem:equivalent to main thm}, we have
\[
{}^{p}h_{t(\lambda)x,t(\lambda)y} = {}^{p}h_{t(\lambda - \sum_{i\in I}a_{i}p^{r}\eta_{i})x,t(\lambda - \sum_{i\in I}a_{i}p^{r}\eta_{i})y}.
\]
We also have
\[
{}^{p}h_{t(\mu)x,t(\mu)y} = {}^{p}h_{t(\mu + \sum_{i\notin I}a_{i}p^{r}\eta_{i})x,t(\mu + \sum_{i\notin I}a_{i}p^{r}\eta_{i})y}
\]
and we get Theorem~\ref{thm:main theorem}.
\end{proof}

We prove Lemma~\ref{lem:equivalent to main thm}.
Let $L(\eta)$ be the irreducible representation of $G^{\vee}$ with lowest weight $\eta$, $\wt L(\eta)$ the set of weights of $L(\eta)$ and $L(\eta)^{[r]}$ its $r$-th Frobenius twist.
Then the set of weights of $L(\eta)^{[r]}$ is $p^{r}\wt L(\eta)$.

For $\lambda\in X^{\vee}$, set $A_{1,\lambda} = \{w\in \widetilde{W}\mid w\le t(\lambda)y,\ \ell(w)\ge \ell(t(\lambda)x)\}$.
Now we take $N$ such that for $\lambda\in X^{\vee}_{-}$ satisfying $N(\lambda) < -N$, we have the following.
\begin{enumerate}
\renewcommand{\labelenumi}{(N\arabic{enumi})}
\item The conclusions of Lemma~\ref{lem:generic Bruhat order} hold.\label{enum:condN, generic Bruhat order}
\item We have $t(\lambda)x \in t(X^{\vee}_{--})W$ and $t(\lambda)y \in t(X^{\vee}_{--})W$.\label{enum:condN, anti-dominant decomposition}
\item We have $N(t(\lambda)y) < -(d + \#\Phi^{+})C_{\Phi}$.\label{enum:condN, estimate of anti-dominant part}
\item Let $w\in A_{1,\lambda}$ and $w = u_{L,w}t(\lambda_{w})u_{R,w}$ be the decomposition in Lemma~\ref{lem:anti-dominant decomposition}.
Then, for any $\nu\in \wt L(\eta)^{[r]} = p^{r}\wt L(\eta)$, there exists $\mu\in X^{\vee}_{+}$ such that $\lambda_{w} + \mu \in X_{--}^{\vee}$ and $\nu - \mu\in X^{\vee}_{-}$.\label{enum:condN, relating non-lowest weight}
(In particular, $\lambda_{w} + \nu\in X^{\vee}_{--}$.)
\end{enumerate}

\begin{lem}
Such an $N$ exists.
\end{lem}
\begin{proof}
The existence of $N$ satisfying condition (N\ref{enum:condN, generic Bruhat order}) follows from Lemma~\ref{lem:generic Bruhat order}.
For conditions (N\ref{enum:condN, estimate of anti-dominant part}) and (N\ref{enum:condN, anti-dominant decomposition}), the existence of $N$ is easy.
We prove that there exists $N$ such that condition (N\ref{enum:condN, relating non-lowest weight}) holds.

Take $\mu \in X^{\vee}_{+}$ such that $\nu - \mu\in X^{\vee}_{-}$ for any $\nu\in \wt L(\eta)^{[r]}$.
Write $y = t(\mu_{y})u_{y}$ where $\mu_{y}\in X^{\vee}$ and $u_{y}\in W$.
Assume that 
\[
\text{$N(\lambda) < -N(\mu_{y}) - (d + \#\Phi^{+})C_{\Phi} - N(\mu)$ and $d = \ell(t(\lambda)y) - \ell(t(\lambda)x)$.}
\]
Note that $t(\lambda)y = t(\lambda + \mu_{y})u_{y}$ is the decomposition in Lemma~\ref{lem:anti-dominant decomposition} since
\[
N(\lambda + \mu_{y})\le N(\lambda) + N(\mu_{y}) < - (d + \#\Phi^{+})C_{\Phi} - N(\mu) \le 0
\]
implies $\lambda + \mu_{y}\in X^{\vee}_{--}$.
(Here we use $N(\lambda_{1} + \lambda_{2})\le N(\lambda_{1}) + N(\lambda_{2})$ for $\lambda_{1},\lambda_{2}\in X^{\vee}$.
This follows from the definition of $N(\lambda)$.)
Then we have
\begin{equation}\label{eq:existence of N, estimate of N(t(lambda)y)}
N(t(\lambda)y) = N(\lambda + \mu_{y}) \le N(\lambda) + N(\mu_{y}) < -(d + \#\Phi^{+})C_{\Phi} - N(\mu).
\end{equation}
Let $w = u_{L,w}t(\lambda_{w})u_{R,w}\in A_{1,\lambda}$ be the decomposition in Lemma~\ref{lem:anti-dominant decomposition}.
Since $w\le t(\lambda)y$, we have
\[
N(w) \le N(t(\lambda)y) + (\ell(t(\lambda)y) - \ell(w))C_{\Phi}
\]
by Proposition~\ref{prop:Xi_mu preserves order} (1).
By $w\in A_{1,\lambda}$, we have $\ell(w) \ge \ell(t(\lambda)x)$.
Hence, 
\[
N(w) \le N(t(\lambda)y) + (\ell(t(\lambda)y) - \ell(t(\lambda)x))C_{\Phi} = N(t(\lambda)y) + dC_{\Phi}.
\]
By \eqref{eq:existence of N, estimate of N(t(lambda)y)}, we have $N(w) < -\#\Phi^{+}C_{\Phi} - N(\mu)$.
Hence,
\[
N(\lambda_{w} + \mu)\le N(\lambda_{w}) + N(\mu) < -\#\Phi^{+}C_{\Phi} \le 0.
\]
Therefore, $\lambda_{w} + \mu\in X^{\vee}_{--}$.
\end{proof}

Fix $\lambda\in X^{\vee}_{-}$ such that $N(\lambda) < -N$.
We set
\[
A_{2,\lambda} = \{w\in \widetilde{W}\mid w\le t(\lambda + p^{r}\eta)y,\ell(w) \ge \ell(t(\lambda)x) + \ell(t(p^{r}\eta))\},
\]
and
\begin{align*}
X_{1} & = \overline{\Fl_{t(\lambda)y}},\\
U_{1} & = \bigcup_{w\in A_{1,\lambda}}\Fl_{w},\\
X_{2} & = \overline{\Fl_{t(\lambda + p^{r}\eta)y}}\cup\bigcup_{\ell(w) < \ell(t(\lambda)x) + \ell(t(p^{r}\eta))}\Fl_{w},\\
U_{2} & = \bigcup_{w\in A_{2,\lambda}}\Fl_{w}.
\end{align*}

We define the functor $\mathbf{F}\colon D^{b}_{(I)}(X_{1})\to D^{b}_{(I)}(\Fl)$ by $\mathbf{F}(\mathcal{F}) = \mathcal{F}\star \mathbf{Z}(\Sat^{-1}(L(\eta)^{[r]}))$.
We prove that this functor satisfies the conditions of Proposition~\ref{prop:starting proposition}, which gives Theorem~\ref{thm:main theorem}.

\begin{lem}\label{lem:estimate of std modules}
Let $w\in \widetilde{W}$ such that $\overline{\Fl_{w}}\subset X_{1}$, $\mathcal{C}$ a Weyl chamber and $\nu\in\wt L(\eta)^{[r]}$.
Let $w = u_{L,w}t(\lambda_{w})u_{R,w}$ be the decomposition in Lemma~\ref{lem:anti-dominant decomposition}.
\begin{enumerate}
\item If $w\notin A_{1,\lambda}$, then $\supp\Delta^{\Fl}(w)\star J_{\nu}^{\mathcal{C}}\subset X_{2}\setminus U_{2}$.
\item If $\nu = p^{r}\eta$ and $w\in A_{1,\lambda}$, then $\Delta^{\Fl}(w)\star J_{u_{R,w}^{-1}(\nu)}^{u_{R,w}^{-1}(\mathcal{C}_{+})}\simeq \Delta^{\Fl}(\Xi_{p^{r}\eta}(w))$.
\item If $\nu\ne p^{r}\eta$ and $w\in A_{1,\lambda}$, then $\supp\Delta^{\Fl}(w)\star J_{u_{R,w}^{-1}(\nu)}^{u_{R,w}^{-1}(\mathcal{C}_{+})}\subset X_{2}\setminus U_{2}$.
\item We have $\supp\Delta^{\Fl}(w)\star J_{\nu}^{u_{R,w}^{-1}(\mathcal{C}_{+})}\subset X_{2}$.
\end{enumerate}
\end{lem}
\begin{proof}
Assume that $\Fl_{w}\not\subset U_{1}$.
Then we have $\ell(w) < \ell(t(\lambda)x)$.
Since $\supp J_{\nu}^{\mathcal{C}}\subset \overline{\Fl_{t(\nu)}}$~\cite[Proposition~4.2.3]{AcharRiche-CentralSheaves}, if $\Fl_{w'}\subset \supp\Delta^{\Fl}(w)\star J_{\nu}^{\mathcal{C}}$, then $w' = w_{1}w_{2}$ where $w_{1}\le w$ and $w_{2}\le t(\nu)$.
In particular, $\ell(w')\le \ell(w) + \ell(t(\nu))$ and we have $\ell(t(\nu))\le \ell(t(p^{r}\eta))$.
Hence, $\ell(w') < \ell(t(\lambda)x) + \ell(t(p^{r}\eta))$.
Therefore, $\supp \Delta^{\Fl}(w)\star J_{\nu}^{\mathcal{C}}\subset X_{2}\setminus U_{2}$.

Assume that $w \in A_{1,\lambda}$.
Then by condition (N\ref{enum:condN, relating non-lowest weight}) and Lemma~\ref{lem:convolution with Wakimoto sheaves for std}, we have $\Delta^{\Fl}(w)\star J_{u_{R,w}^{-1}(\nu)}^{u_{R,w}^{-1}(\mathcal{C}_{+})}\simeq \Delta^{\Fl}(wt(u_{R,w}^{-1}(\nu)))$.
We have $wt(u_{R,w}^{-1}(\nu)) = u_{L,w}t(\lambda_{w} + \nu)u_{R,w} = \Xi_{\nu}(w)$.
This proves (2).

Condition (N\ref{enum:condN, relating non-lowest weight}) implies $\lambda_{w} + \nu\in X^{\vee}_{--}$.
Hence, $wt(u_{R,w}^{-1}(\nu)) = u_{L,w}t(\lambda_{w} + \nu)u_{R,w}$ is the decomposition in Lemma~\ref{lem:anti-dominant decomposition}.
Therefore, by Lemma~\ref{lem:anti-dominant decomposition}, we have
\[
\ell(wt(u_{R,w}^{-1}(\nu))) = \ell(w) - \langle 2\rho,\nu\rangle.
\]
Since $\nu\ne p^{r}\eta$, $\nu - p^{r}\eta \in p^{r}(\sum_{\alpha\in\Phi^{+}}\Z_{\ge 0}\alpha^{\vee}\setminus \{0\})$.
Hence, $\langle 2\rho,\nu\rangle \ge \langle 2\rho,p^{r}\eta\rangle + 2p^{r}$.
Therefore,
\[
\ell(wt(u_{R,w}^{-1}(\nu))) \le \ell(w) - \langle 2\rho,p^{r}\eta\rangle - 2p^{r} = \ell(w) + \ell(t(p^{r}\eta)) - 2p^{r}.
\]
Since $w \le t(\lambda)y$, we get
\[
\ell(wt(u_{R,w}^{-1}(\nu)))\le \ell(t(\lambda)y) + \ell(t(p^{r}\eta)) - 2p^{r}.
\]
The condition on $r$ implies
\[
\ell(wt(u_{R,w}^{-1}(\nu))) < \ell(t(\lambda)y) + \ell(t(p^{r}\eta)) - d = \ell(t(\lambda)x) + \ell(t(p^{r}\eta)).
\]
We get (3). By Corollary~\ref{cor:isom as ordered sets,, used for the proof of main theorem}, we have $\Xi_{p^{r}\eta}(w)\le \Xi_{p^{r}\eta}(t(\lambda)y) = t(\lambda + p^{r}\eta)y$ for $w\in A_{1,\lambda}$.
Hence, (4) is a consequence of (1), (2) and (3).
\end{proof}

The proof of the following lemma is the same as the proof of the above lemma.
\begin{lem}\label{lem:estimated of costd modules}
Let $w\in \widetilde{W}$ such that $\overline{\Fl_{w}}\subset X_{1}$ and $\nu\in\wt L(\eta)^{[r]}$.
Let $w = u_{L,w}t(\lambda_{w})u_{R,w}$ be the decomposition in Lemma~\ref{lem:anti-dominant decomposition}.
\begin{enumerate}
\item If $\nu = p^{r}\eta$ and $w\in A_{1,\lambda}$, then $\nabla^{\Fl}(w)\star J_{u_{R,w}^{-1}(\nu)}^{u_{R,w}^{-1}(\mathcal{C}_{-})}\simeq \nabla^{\Fl}(\Xi_{p^{r}\eta}(w))$.
\item If $\nu\ne p^{r}\eta$ and $w\in A_{1,\lambda}$, then $\supp\nabla^{\Fl}(w)\star J_{u_{R,w}^{-1}(\nu)}^{u_{R,w}^{-1}(\mathcal{C}_{-})}\subset X_{2}\setminus U_{2}$.
\end{enumerate}
\end{lem}

\begin{lem}\label{lem:proof of main thm, isom of ordered sets}
We have $\Xi_{p^{r}\eta}(A_{1,\lambda}) = A_{2,\lambda}$ and $\Xi_{p^{r}\eta}\colon A_{1,\lambda}\to A_{2,\lambda}$ is an isomorphism of ordered sets and $\ell(\Xi_{p^{r}\eta}(w)) - \ell(w) = \ell(t(p^{r}\eta))$ for any $w\in A_{1,\lambda}$.
\end{lem}
\begin{proof}
Let $w\in A_{1,\lambda}$.
By applying Corollary~\ref{cor:isom as ordered sets,, used for the proof of main theorem} to $\Xi_{p^{r}\eta}\colon A_{1,\lambda}\to \Xi_{p^{r}\eta}(A_{1,\lambda})$, we have 
\[
\Xi_{p^{r}\eta}(w)\le \Xi_{p^{r}\eta}(t(\lambda)y) = t(\lambda + p^{r}\eta)y
\]
from $w\le t(\lambda)y$ and 
\[
\ell(\Xi_{p^{r}\eta}(w)) = \ell(w) + \ell(t(p^{r}\eta))\ge \ell(t(\lambda)x) + \ell(t(p^{r}\eta))
\]
from $\ell(w)\ge \ell(t(\lambda)x)$.
Hence, $\Xi_{p^{r}\eta}(w)\in A_{2,\lambda}$.
Therefore, we have $\Xi_{p^{r}\eta}(A_{1,\lambda})\subset A_{2,\lambda}$.
By the same argument, we have $\Xi_{-p^{r}\eta}(A_{2,\lambda})\subset A_{1,\lambda}$.
Hence, $A_{2,\lambda}\subset \Xi_{p^{r}\eta}(A_{1,\lambda})$.
The lemma follows from Corollary~\ref{cor:isom as ordered sets,, used for the proof of main theorem}.
\end{proof}

\begin{proof}[Proof of Lemma~\ref{lem:equivalent to main thm}]
By the Wakimoto filtration and Lemma~\ref{lem:estimate of std modules} (4), we have $\supp\mathbf{F}(\Delta^{\Fl}(w))\subset X_{2}$ for any $w\in \widetilde{W}$ such that $\overline{\Fl_{w}}\subset X_{1}$.
The category $D^{b}_{(I)}(X_{1})$ is generated by $\Delta^{\Fl}(w)$ for $w\in \widetilde{W}$ such that $\overline{\Fl_{w}}\subset X_{1}$ as a triangulated category.
Hence, for any $\mathcal{F}\in D^{b}_{(I)}(X_{1})$, we have $\supp\mathbf{F}(\mathcal{F})\subset X_{2}$.
Therefore, the functor $\mathbf{F}$ induces a functor $D^{b}_{(I)}(X_{1})\to D^{b}_{(I)}(X_{2})$, which is denoted by the same letter $\mathbf{F}$.
We check the conditions of Proposition~\ref{prop:starting proposition} for the functor $\mathbf{F}$.

Let $\mathcal{F}\in D^{b}_{(I)}(X_{1})$ and $A'\subset A_{1,\lambda}$ a subset such that $\supp \mathcal{F}\subset (X_{1}\setminus U_{1})\cup\bigcup_{w\in A'}\Fl_{w}$.
We prove $\supp\mathbf{F}(\mathcal{F})\subset (X_{2}\setminus U_{2})\cup\bigcup_{w\in \Xi_{p^{r}\eta}(A')}\Fl_{w}$.
Since $\supp\mathcal{F}$ is closed, we may assume that $\bigcup_{w\in A'}\Fl_{w}$ is closed in $U_{1}$.
Then, as a triangulated category, the category of $\mathcal{F}$ such that $\supp\mathcal{F}\subset (X_{1}\setminus U_{1})\cup\bigcup_{w\in A'}\Fl_{w}$ is generated by $\Delta^{\Fl}(z)$ for $z\in \widetilde{W}$ such that $\overline{\Fl_{z}}\subset (X_{1}\setminus U_{1})\cup \bigcup_{w\in A'}\Fl_{w}$.
Hence, we may assume $\mathcal{F} = \Delta^{\Fl}(z)$ for such $z$.
If $z\notin A_{1,\lambda}$, then $\supp \mathbf{F}(\Delta^{\Fl}(z))\subset X_{2}\setminus U_{2}$ by the Wakimoto filtration and Lemma~\ref{lem:estimate of std modules} (1).
Hence, we may assume that $z\in A'$.
In this case, we have $\supp \mathbf{F}(\Delta^{\Fl}(z))\subset (X_{2}\setminus U_{2})\cup \overline{\Fl_{\Xi_{p^{r}\eta}(z)}}$ by the Wakimoto filtration and Lemma~\ref{lem:estimate of std modules}.
By Lemma~\ref{lem:proof of main thm, isom of ordered sets}, $\bigcup_{w\in A'}\Fl_{\Xi_{p^{r}\eta}(w)}$ is closed in $U_{2}$.
Hence, $(X_{2}\setminus U_{2})\cup \overline{\Fl_{\Xi_{p^{r}\eta}(z)}}\subset (X_{2}\setminus U_{2})\cup\bigcup_{w\in \Xi_{p^{r}\eta}(A')}\Fl_{w}$.
This implies condition (\ref{enum:starting prop, support}) of Proposition~\ref{prop:starting proposition}.

By the Wakimoto filtration, $\mathbf{F}(\Delta^{\Fl}(w))$ has a filtration with graded pieces $\Delta^{\Fl}(w)\star J_{u_{R,w}^{-1}(\nu)}^{u_{R,w}^{-1}(\mathcal{C}_{+})}$ for $\nu\in \wt L(\eta)^{[r]}$ where $w = u_{L,w}t(\lambda_{w})u_{R,w}$ is the decomposition in Lemma~\ref{lem:anti-dominant decomposition}.
By Lemma~\ref{lem:estimate of std modules} (2)(3), one graded piece is $\Delta^{\Fl}(\Xi_{p^{r}\eta}(w))$ and the other graded pieces are supported on $X_{2}\setminus U_{2}$.
We have the same conclusion for $\mathbf{F}(\nabla^{\Fl}(w))$ by Lemma~\ref{lem:estimated of costd modules}.
Hence, condition (\ref{enum:starting prop, standard objects}) of Proposition~\ref{prop:starting proposition} is satisfied.

Conditions (\ref{enum:starting prop, ordered sets}) and (\ref{enum:starting prop, length}) of Proposition~\ref{prop:starting proposition} follow from Lemma~\ref{lem:proof of main thm, isom of ordered sets}.
\end{proof}

\appendix
\section{Examples in type $A_{1}^{(1)}$}\label{appendix:examples in type A_1^1}
Let $(X,\Phi,X^{\vee},\Phi^{\vee}) = (\Z,\{1,-1\},\Z,\{2,-2\})$ be the root datum of $\mathrm{PGL}_{2}$, $\Phi^{+} = \{1\}$, $W$ the finite Weyl group, $\widetilde{W} = W\ltimes \Z$  and $s$ the non-trivial element in $W$.
Let $\{H_{w}\mid w\in  \widetilde{W}\}$ be the standard basis of the Hecke algebra of $\widetilde{W}$.
A formula for $p$-Kazhdan-Lusztig elements ${}^{p}\underline{H}_{x} = \sum_{y\le x}{}^{p}h_{y,x}H_{y}$ of this root datum can be found in \cite[Proposition~4.8]{MR3959656}.
For $n\in \Z_{\ge 0}$, we put
\[
w_{n} = \begin{cases}
  t(-n) & (\text{if $n$ is even}),\\
  t(-(n - 1))s & (\text{if $n$ is odd}).
\end{cases}
\]
For $n\in \Z_{> 0}$ with the $p$-adic expansion $n = \sum_{i = 0}^{l}a_{i}p^{i}\ (0\le a_{i}\le p - 1,\ a_{l}\ne 0)$, we set
\[
S_{p}(n) = \left\{\sum_{i = 0}^{l - 1}\varepsilon_{i}a_{i}p^{i} + a_{l}p^{l}\mid \varepsilon_{i}\in \{1,-1\}\right\}.
\]
In the notation in \cite{MR3959656}, we have $w_{n} = \underline{n}$ and $S_{p}(n)  = \supp_{p}(n - 1)$.
Then \cite[Proposition~4.8]{MR3959656} and \cite[7.3. Proposition]{MR1974442} give
\[
{}^{p}\underline{H}_{w_{m}} = \sum_{j\in S_{p}(m)}\underline{H}_{w_{j}} = \sum_{j\in S_{p}(m)}\sum_{x\le w_{j}}v^{j - \ell(x)}H_{x}.
\]
Here, $\underline{H}_{w}$ is the Kazhdan-Lusztig element (the case of characteristic $0$).
In particular, we have
\[
{}^{p}h_{w_{n},w_{m}} = \sum_{j\in S_{p}(m),n\le j}v^{j - n}.
\]
The effect of the translation is given as follows.
\begin{lem}
Let $m,n\in \Z_{\ge 0}$ and $\lambda\in\Z_{\le 0}$.
Then ${}^{p}h_{t(\lambda)w_{n},t(\lambda)w_{m}} = {}^{p}h_{w_{n - \lambda},w_{m - \lambda}}$.
\end{lem}
\begin{proof}
If $\lambda$ is even, then $t(\lambda)w_{n} = w_{n - \lambda}$ and $t(\lambda)w_{m} = w_{m - \lambda}$.
Assume that $\lambda$ is odd.
Let $\omega = st(-1)$.
If $n$ is even, then $t(\lambda)w_{n} = t(-n+\lambda) = t(-(n - \lambda - 1))s\omega$.
If $n$ is odd, then $t(\lambda)w_{n} = t(-n + 1 + \lambda)s = t(-(n - \lambda))\omega$.
Hence, ${}^{p}h_{t(\lambda)w_{n},t(\lambda)w_{m}} = {}^{p}h_{w_{n - \lambda}\omega,w_{m - \lambda}\omega}$.
Since $\ell(\omega) = 0$ by \eqref{eq:length formula}, we have ${}^{p}h_{w_{n - \lambda}\omega,w_{m - \lambda}\omega} = {}^{p}h_{w_{n - \lambda},w_{m - \lambda}}$.
\end{proof}

Consider the case $m = n + 2$.
Let $n + 2 = \sum_{i = 0}^{l}a_{i}p^{i}$ be the $p$-adic expansion of $n + 2$ and let $j = \sum_{i = 0}^{l}\varepsilon_{i}a_{i}p^{i}\in S_{p}(n + 2)$ where $\varepsilon_{l} = 1$.
Set $I = \{i\in \{0,\ldots,l - 1\}\mid a_{i}\ne 0,\ \varepsilon_{i} = -1\}$.
Then $j = n + 2 - \sum_{i\in I}2a_{i}p^{i}$.
Hence, $n\le j$ implies $\sum_{i\in I}a_{i}p^{i}\le 1$.
This happens only if $I = \emptyset$ or $I = \{0\}, a_{0} = 1$.
Note that $a_{0} = 1$ is equivalent to $n\equiv -1\pmod{p}$.
Hence,
\[
{}^{p}h_{w_{n},w_{n + 2}} = 
\begin{cases}
v^{2} & (n\not\equiv -1\pmod{p}),\\
v^{2} + 1 & (n\equiv -1\pmod{p}).
\end{cases}
\]
Therefore, ${}^{p}h_{t(\lambda)w_{n},t(\lambda)w_{n + 2}} = {}^{p}h_{w_{n - \lambda},w_{n + 2 - \lambda}}$ is not stable for sufficiently negative $\lambda$, but if one fixes $\lambda\pmod{p}$, then it is stable.

We can generalize this phenomenon.
\begin{prop}
Let $d\in\Z_{> 0}$ and $r$ the minimal non-negative integer such that $2p^{r} > d$.
Then $p^{r}$ is equal to the minimal positive integer $k$ such that for all $n\in\Z_{\ge 0}$,  ${}^{p}h_{t(k\lambda)w_{n},t(k\lambda)w_{n + d}}$ is stable for sufficiently negative $\lambda$.
\end{prop}
\begin{proof}
First, we describe ${}^{p}h_{w_{n},w_{n + d}}$.
Let $n + d = \sum_{i = 0}^{l}a_{i}p^{i}$ be the $p$-adic expansion of $n + d$.
Then an element $j\in S_{p}(n + d)$ is given by $n + d - 2\sum_{i\in I}a_{i}p^{i}$ for some $I\subset \{i\in \{0,\ldots,l - 1\}\mid a_{i}\ne 0\}$.
Then $n\le j$ is equivalent to $\sum_{i\in I}a_{i}p^{i}\le d/2$.
Hence, we have
\[
{}^{p}h_{w_{n},w_{n + d}} = \sum_{I,\sum_{i\in I}a_{i}p^{i}\le d/2}v^{d - 2\sum_{i\in I}a_{i}p^{i}}.
\]

Since $\sum_{i \in I}a_{i}p^{i}\le d/2$, if $i \ge r$, then $i\notin I$.
Therefore, ${}^{p}h_{w_{n},w_{n + d}}$ depends only on $a_{0},\ldots,a_{r - 1}$.
This implies that ${}^{p}h_{t(p^{r}\lambda)w_{n},t(p^{r}\lambda)w_{n + d}} = {}^{p}h_{w_{n - p^{r}\lambda},w_{n + d - p^{r}\lambda}}$ does not depend on $\lambda\in\Z_{\le 0}$.
Hence, $k\le p^{r}$ where $k$ is as in the proposition.

Note that, in general, for $a,b\in\Z_{>0}$, if ${}^{p}h_{t(a\lambda)w_{n},t(a\lambda)w_{n + d}}$ and ${}^{p}h_{t(b\lambda)w_{n},t(b\lambda)w_{n + d}}$ are stable for sufficiently negative $\lambda$ for all $n\in\Z_{\ge 0}$, then for the greatest common divisor $c$ of $a,b$ and sufficiently negative $\lambda$, ${}^{p}h_{t(c\lambda)w_{n},t(c\lambda)w_{n + d}}$ is stable.
Therefore, $k$ is a power of $p$.
We prove that $k > p^{r - 1}$ if $r > 0$.
Take $n$ such that $n + d \equiv 0\pmod{p^{r}}$.
Then $a_{0}  = \cdots = a_{r - 1} = 0$.
Since $i\notin I$ if $i \ge r$, we have $I = \emptyset$.
Hence, ${}^{p}h_{w_{n},w_{n + d}} = v^{d}$.
On the other hand, we have $n + d + p^{r - 1} = p^{r - 1} + \sum_{i \ge r}a_{i}p^{i}$.
Therefore, in the calculation of ${}^{p}h_{w_{n + p^{r - 1}},w_{n + d + p^{r - 1}}}$, we can take $I = \{r - 1\}$ since $p^{r - 1}\le d/2$ by the minimality of $r$.
Hence, ${}^{p}h_{w_{n + p^{r - 1}},w_{n + d + p^{r - 1}}} = v^{d} + v^{d - 2p^{r - 1}}$.
This implies $k > p^{r - 1}$.
\end{proof}

\end{document}